\documentclass[12pt]{article}

\usepackage{CJK,CJKnumb,amsmath}
\usepackage{amsfonts}
\usepackage{amsthm}
\usepackage{geometry}
\usepackage{mathrsfs}
\usepackage{amsmath}
\usepackage{amssymb}
\usepackage{amsfonts}
\usepackage[percent]{overpic}
\usepackage{bm}
\usepackage[all]{xy}
\usepackage{graphicx}
\usepackage{subfigure}
\usepackage{latexsym}
\usepackage[colorlinks, linkcolor=blue, anchorcolor=blue, citecolor=blue]{hyperref}
\usepackage{epigraph}
\usepackage{hyperref}
\usepackage{fancyhdr}
\usepackage{comment}

\usepackage{mathtools}
\mathtoolsset{showonlyrefs}

\numberwithin{equation}{section}
\usepackage{color}
\usepackage{orcidlink}

\newtheorem{definition}{Definition}[section]
\newtheorem{theorem}{Theorem}[section]

\newtheorem{lemma}{Lemma}[section]
\newtheorem{proposition}{Proposition}[section]
\newtheorem{corollary}{Corollary}[section]

\newcommand{\sing}[1]{\mathrm{sing}(#1^{-1})}

\author{Weiwei Cui\orcidlink{0000-0003-2505-4710} and Lingrui Wang\orcidlink{0009-0007-4360-7338}}

\date{\today}

\title{Absence of invariant line fields for escaping Speiser entire functions}

\begin{document}

\maketitle

\begin{abstract}
We study transcendental entire functions with finitely many singular values which are either attracted by some attracting cycles or escape to infinity. We prove that such functions support no invariant line fields on their Julia sets. This gives a partial generalization of results of Urba\'nski-Zdunik and Astorg. The proof employs the transfer operator method. 

\end{abstract}

\section{Introduction and main results}\label{sec: introduction}

 We study iterative behaviours of transcendental entire functions. Let $f$ be transcendental and entire. The Fatou set $F(f)$ is defined as the set of points $z$ for which the iterates $\{f^n\}_{n \ge 0}$ form a normal family in a neighborhood of $z$. The Julia set $J(f)$ is the complement of $F(f)$. The escaping set $I(f)$ consists of points tending to $\infty$ under iterates. These are the main concepts in transcendental dynamics and have been studied thoroughly \cite{BR25}. We refer to \cite{bergweiler1} for an introduction to transcendental dynamics.

Hyperbolic dynamics has been understood very well. The main feature for hyperbolic maps is the uniform expansion on the Julia set (uniform hyperbolicity) \cite{Rem09}. This, in particular, means that the Julia set cannot contain any singular values. Allowing singular values in the Julia set will usually destroy this uniform expansion and presents difficulty in understanding their dynamical behaviours. However, non-hyperbolic maps with certain weak expansion property (non-uniform hyperbolicity) are expected to share many properties with hyperbolic ones, and thus could be understood clearly as well. In transcendental dynamics, it still awaits for further exploration.

For the exponential family $\{\lambda e^z: \lambda\in\mathbb{C}\setminus\{0\}\}$, many results have been obtained. For instance, Urba\'nski and Zdunik studied structural stability of certain exponential maps which have some derivative growth along the orbit of the singular value \cite{UZ07}. Benini showed that if the singular value is non-recurrent, the derivatives along the singular orbit grow at least exponentially \cite{benini3}. These works are the foundations for studying perturbations in the parameter space of exponential maps \cite{AC24a}.

For general entire functions, in a recent work, Aspenberg and the first author proposed a notion of Misiurewicz entire functions and studied their perturbations in the parameter space \cite{AC24b}. Their work builds on a previous result of Rempe and van Strien \cite{RvS11} and respectively Graczyk, Kotus and Swiatek \cite{GKS04} about absence of invariant line fields.

In this paper, we continue this line of research and study functions with \emph{escaping} singular behaviours. In contrast with polynomials, the escaping set of a transcendental entire function always intersects with the Julia set \cite{Ere89}. Thus escaping singular behaviours may not be stable. However, the strong uniform expansion on the escaping set established for entire functions with a bounded set of singular values by Eremenko and Lyubich \cite{EL92} provides a promising way of understanding escaping functions.

To be more specific, let $f$ be transcendental and entire, and let $\sing{f}$ be the set of singularities of the inverse of $f$, consisting of critical and asymptotic values of $f$. 
The post-singular set of $f$ is defined as
$$P(f)=\overline{\bigcup_{n \ge 0}f^n(\sing{f})}.$$
We say that $f$ belongs to the Eremenko-Lyubich class $\mathcal B$ if $\sing{f}$ is bounded; and $f$ belongs to the Speiser class $\mathcal S$ if $\sing{f}$ is a finite set. In particular, we have $\mathcal{S}\subset\mathcal{B}$. These functions were introduced into complex dynamics by Eremenko and Lyubich \cite{EL92} and have attracted an intensive research since then. They proved that for $f\in\mathcal{B}$ one always has $I(f)\subset J(f)$.

Our proposed notion of escaping entire functions is then as follows.

\begin{definition}\label{def: escaping function}
    Let $f \in \mathcal{B}$ be transcendental and entire. We say that $f$ is escaping, if $f$ is non-hyperbolic and satisfies the following conditions:
    \begin{enumerate}
        \item[$(i)$] $P(f) \cap F(f)$ is compactly contained in $F(f)$;
        \item[$(ii)$] $\sing{f} \cap J(f) \subset I(f)$.
    \end{enumerate}
\end{definition}

An example of escaping entire functions is $e^z$. Escaping entire functions already appeared in earlier works, e.g., \cite{MR} and \cite{lazebnik}. In particular, Lazebnik constructed an escaping entire function with wandering domains \cite{lazebnik}. This implies that the Teichm\"uller space of this function is of infinite dimensional. Thus escaping functions may have complicated dynamical properties. We shall therefore restrict ourselves to the class $\mathcal{S}$.

The main focus of this paper is to study absence of invariant line fields for escaping entire functions in the Speiser class. This will then be used to study perturbations in the parameter space in a forthcoming paper.  Recall that an $f$-invariant line field is a measurable Beltrami differential $\mu d\bar{z}/dz$ with $|\mu|=1$ such that $f^* \mu=\mu$ almost everywhere. $f$ supports an invariant line field on the Julia set if an invariant line field exists on a positive measure subset of the Julia set.


Our main result is as follows.

\begin{theorem}\label{thm: NILF}
    Let $f \in \mathcal{S}$ be escaping. Then $f$ supports no invariant line fields on $J(f)$. 
\end{theorem}

The theorem makes sense only when the Julia set has positive measure. It extends the previous work of Astorg \cite{Ast22}. 



\medskip

Although our main purpose of this paper is to provide a tool for studying perturbations in the parameter space, the absence of invariant line fields is also important in its own right. In the dynamics of holomorphic functions, absence of invariant line fields (NILF for short) is proposed as a conjecture that implies the Fatou conjecture \cite{MSS83, McM94b}. Therefore, it has attracted a lot of attention since the beginning in rational dynamics; see, for instance, \cite{Hub93, McM94a, Shen03} among others. 

In transcendental dynamics, however, NILF needs not hold.  Eremenko and Lyubich constructed a transcendental function which carries an invariant line field on the Julia set (and also the escaping set) \cite{EL87}. However, NILF has been proved to be true on certain subsets of the Julia set; for example, \cite{MR12} and \cite{Rem09} (see also \cite{cuiwangrigidity}).

\medskip

Before getting into the proof of our result, we would like to discuss existing approaches to the absence of invariant line fields in transcendental dynamics. The first is a large scale argument from McMullen \cite{McM94a}. Roughly speaking, one proves that typical points in the Julia set will reach certain large scale infinitely often (with respect to certain metric). Graczyk, Kotus and Swiatek had used this approach to prove absence of ILF for certain classes of entire functions \cite{GKS04}. This was later generalized to functions $f \in \mathcal{B}$ with $P(f)$ bounded and non-recurrent critical points \cite{RvS11} or $f \in \mathcal{S}$ with $f(\mathbb{R}) \subset \mathbb{R}$ and $\sing{f} \subset \mathbb{R}$ \cite{RvS15}. 

Another approach is studying fixed points of the transfer operator (see \S \ref{sec: transfer operator} for definition). This has been applied in several cases. For instance, in \cite{DMS05} the approach is used to prove absence of ILF on the Julia set if the function satisfies some summability condition and additional topological conditions. In \cite{UZ07}, A stronger result, i.e. transversality of the singular orbit, was obtained if $f$ is a Collet-Eckmann exponential map and either $P(f)$ is nowhere dense and of measure zero, or the singular orbit is non-recurrent. This is the approach that we will follow in this paper.


\subsection*{Sketch of proof}
The underlying idea is that a summable singular value or a singular value either attracted by attracting periodic points should be preserved by quasiconformal deformations. Thus the escaping condition should provide certain rigidity and rule out potential invariant line fields. 

Suppose by contradiction that $f$ supports an invariant line field $\mu$ on $J(f)$. Then $|\mu|=1$ on a subset of $J(f)$ of positive measure. The invariance of $\mu$ implies that $\mu$ is a fixed point of the Beltrami operator $B_f$ and thus $\mu \in \mathrm{ker} \; B_f-\mathrm{Id}$. By the duality of $B_f$ and the transfer operator $\mathcal{R}$, the integral functional $I_{\mu}$ annihilates the image of $\Delta=\mathcal{R}-\mathrm{Id}$ on $L^1(J(f))$ \eqref{eq: integral =0}. In particular, it annihilates the image of a finite-dimensional subspace $X_2$ under $\Delta$. However, $\Delta X_2$ is a space spanned by rational kernels $\gamma_a$ (Lemma \ref{lm: action on X_2}), with $a$ an attracting fixed point or a singular value. This inspires the study on the action of $\Delta$ on rational kernels in \S \ref{sec: action on kernels}. In addition, to ensure the convergence of the pull-back of rational kernels along singular orbits, the summability of escaping singular values (Lemma \ref{lm: summable with respect to the Euclidean metric}, \ref{lm: summable with respect to hyperbolic metric}) was involved.

By the generalized Cauchy-Pompeiu formula (Lemma \ref{lm: generalized Cauchy-Pompeiu}), the integral $\int_{\mathbb{C}} \mu \cdot \gamma_{\zeta}$ gives the coefficient of the quasiconformal vector field $\alpha$, normalized by $\alpha(0)=\alpha(1)=\alpha(\infty)=0$, satisfying $\bar{\partial} \alpha=\mu$ in the distributional sense. Thus $\alpha $ vanishes at attracting fixed points and singular values $a$. The pull-back vector field $\beta=\alpha \circ f/f'$ of $\alpha$ via $f$ also solves $\bar{\partial} \beta=\mu$ since $f$ is holomorphic. Weyl's lemma yields that $\beta-\alpha$ is a holomorphic vector field on $\hat{\mathbb{C}}$, which must be identically zero since it vanishes at more than $3$ points. In other words, $\alpha$ is $f$-invariant \eqref{eq: pullback invariant}. 

For any repelling periodic point $z_0$, the invariance of $\alpha$ implies that $\alpha$ vanishes at $z_0$. The density of repelling periodic points in $J(f)$, together with $\mu=\bar{\alpha}$ supporting on $J(f)$, gives the holomorphy of $\alpha$ on $\hat{\mathbb{C}}$, i.e. $\mu=\bar{\partial} \alpha=0$ almost every where. This leads to a contradiction that $|\mu|=1$ on a set of positive measure.

\subsection*{Notations}
\begin{itemize}
    \item $D(z,r)$ is the Euclidean disk around $z$, of radius $r$;
    \item $\|\cdot\|$ is the norm on $L^1(J(f))$, sometimes we also use $\|\cdot\|_{\mathbb{C}}$, which is the norm on $L^1(\mathbb{C})$.
\end{itemize}




\section{Preliminaries}\label{sec: preliminaries}
In this section, we collect some properties of escaping function $f \in \mathcal{S}$. 

\subsection{Dynamics of escaping Speiser functions}\label{ss: dynamics of escaping Speiser functions}
In this section, we give some dynamical properties of $f$. For the sake of convenience, we summarize them into the following proposition. 
\begin{proposition}\label{prop: dynamical properties}
    Let $f \in \mathcal{S}$ be escaping. Then 
    \begin{enumerate}
        \item[$(1)$] $P(f) \cap J(f)$ is discrete. Thus $P(f)$ does not accumulate at any point in $J(f)$;
        \item[$(2)$] There are neither parabolic basins nor Siegel disks. Thus Fatou components are mapped to the basins of attracting periodic points;
        \item[$(3)$] Periodic points of $f$ are either attracting or repelling;
        \item[$(4)$] $P(f) \cap F(f)$ is attracted by finitely many attracting periodic points, and only finitely many Fatou components intersect with $P(f)$;
        \item[$(5)$] $P(f)$ is the union of $\{f^n(s): s \in \sing{f}, n \ge 0\}$ and attracting periodic points of $f$.
    \end{enumerate}
\end{proposition}

\begin{proof}
    Since $\sing{f} \cap J(f) \subset I(f)$ and $\sing{f}$ is finite, the orbit of $\sing{f} \cap J(f)$ is discrete. 
    
   Since $f\in\mathcal{S}$, it has no wandering domains and Baker domains by \cite{EL92}. By definition, $P(f) \cap F(f)$ is compact and thus $f$ has no parabolic domains (see for example \cite{Mil06}, Theorem 10.15). The boundary of a Siegel disk is contained in $P(f)\cap J(f)$ \cite{bergweiler1} and thus must have finite accumulation point. So $f$ has no Siegel disks.

   $f$ cannot have Cremmer periodic points, which are limit points of $P(f)$ if exist (\cite{Mil06}, Theorem 11.17).  So all periodic points are either attracting or repelling. Moreover, since $P(f) \cap F(f)$ is compactly contained in $F(f)$. It is covered by finitely many Fatou components. Furthermore, there are only finitely many attracting periodic points.

   By $(1)$, $P(f) \cap J(f)=\{f^n(s): s \in \sing{f} \cap J(f), n \ge 0\}$. By $(3)$, $P(f) \cap F(f)$ accumulates at attracting periodic points. Hence $(5)$ follows.
\end{proof}

In the above proposition we have restricted ourselves to the class $\mathcal{S}$, although Definition \ref{def: escaping function} is proposed for the general class $\mathcal{B}$. As mentioned in the introduction, escaping functions in the class $\mathcal{B}$ may have wandering domains \cite{lazebnik}.

\subsection{Logarithmic transform}\label{ss: logarithmic transform}

One of the useful tools in studying functions in the class $\mathcal{B}$ is a logarithmic change of coordinate, which was introduced into dynamics by Eremenko and Lyubich \cite{EL92}. 

\medskip

Since $f\in\mathcal{B}$, let $R>0$ be large enough so that $\sing{f} \cup \{f(0)\} \subset D(0,R)$. Let $V=\mathbb{C} \setminus \overline{D(0,R)},\, W=\exp^{-1}(V)$, $H_{> \log R}=\{w \in \mathbb{C}: \mathrm{Re} \; w>\log R\}$. Since $\sing{f} \subset D(0,R)$, $f$ is a universal covering on every component of $V$. Then there is a holomorphic mapping $F: W \to H_{>\log R}$ such that 
\begin{equation}\label{eq: logarithmic transform}
    \exp \circ F=f \circ \exp.
\end{equation}
$F$ thus obtained is called a \emph{logarithmic transform} of $f$. The components of $V$ and $W$ are called tracts of $f$ and $F$ respectively. The logarithmic transform $F$ maps every tract $T$ onto $H_{>\log R}$ conformally. 

A basic property of $F$ is the uniform expansion on tracts (\cite{EL92}, Lemma 1):
\begin{equation}\label{eq: expanding on F-plane}
    |F'(w)| \ge \frac{\mathrm{Re} \; F(w)-\log R}{4\pi}, \quad w \in W.
\end{equation}
In terms of $f$, \eqref{eq: expanding on F-plane}, combined with \eqref{eq: logarithmic transform} , gives
\begin{equation}\label{eq: expanding on f-plane}
    |f'(z)| \ge \frac{\log |f(z)|-\log R}{4\pi} \frac{|f(z)|}{|z|}. 
\end{equation}

Suppose that $f \in \mathcal{S}$ is escaping. Fix $\eta>0$ sufficiently small. There is an integer $N$ such that $|f^n(s)|>e^{4\pi(1+\eta)}R$ for $s \in \sing{f} \cap J(f)$ and for $n \ge N$. That $s \in \sing{f} \cap J(f)$ implies the following summability.  

\begin{lemma}\label{lm: summable with respect to the Euclidean metric}
    Let $s \in \sing{f} \cap J(f)$, $N$ be as above. We have     
    \begin{equation}\label{eq: Euclidean summability}
        \sum_{n \ge 0} \frac{1}{|(f^n)'(f^N(s))|}<+\infty.
    \end{equation}
\end{lemma}
\begin{proof}
    By \eqref{eq: expanding on f-plane}, we have 
    \begin{equation}\label{eq: |(f^n)'| estimate}
        \begin{split}
            |(f^n)'(f^N(s))| & \ge \frac{1}{(4\pi)^n} \frac{|f^n(f^N(s))|}{|f^N(s)|} \prod_{k=1}^{n} \log \frac{|f^{k+N}(s)|}{R} \\
            & \ge \frac{e^{4\pi(1+\eta)}R}{|f^N(s)|} \left(1+\eta\right)^n. 
        \end{split}
    \end{equation}
    Therefore, 
    \begin{equation*}
        \sum_{n \ge 0} \frac{1}{|(f^n)'(f^N(s))|} \le \frac{|f^N(s)|}{e^{4\pi (1+\eta)}R} \sum_{n \ge 0} \left(1+\eta\right)^{-n}<+\infty.
    \end{equation*}
\end{proof}

Since $f^n(s)$ for $n \ge N$ stay outside of $D(0,R)$, we could consider the derivative with respect to the hyperbolic metric on $\Delta_R$. The density of this hyperbolic metric is 
$$\rho_R(z)=\frac{1}{|z| \log |z|/R}. $$
So the derivative of $f$ with respect to this metric is 
$$\|f'(z)\|_R=\frac{\rho_R(f(z)) |f'(z)|}{\rho_R(z)}=\frac{|f'(z)||z| \log |z|/R}{|f(z)| \log |f(z)|/R}. $$  

\begin{lemma}\label{lm: summable with respect to hyperbolic metric}
    Let $s \in \sing{f} \cap J(f)$ and $N$ as above. We have
    \begin{equation}\label{eq: hyperbolic summability}
        \sum_{n \ge 0} \frac{1}{\|(f^n)'(f^{N}(s))\|_R}<+\infty.
    \end{equation}
\end{lemma}
\begin{proof}
    By \eqref{eq: expanding on f-plane} and $|f^{k+N}(s)| \ge e^{4\pi(1+\eta)}R$ for $k \ge 0$,
    \begin{equation}\label{eq: ||(f^n)'|| estimate}
        \begin{split}
            \|(f^n)'(f^N(s))\|_R & = \prod_{k=0}^{n-1} |f'(f^{k+N}(s))| \frac{|f^{k+N}(s)|}{|f^{k+1+N}(s)|} \frac{\log |f^{k+N}(s)|/R}{\log |f^{k+1+N}(s)|/R} \\
            & \ge \frac{1}{(4\pi)^n} \prod_{k=0}^{n-1} \log \frac{|f^{k+N}(s)|}{R} \\
            & \ge \left(1+\eta\right)^n.
        \end{split}
    \end{equation}
    This gives
    \begin{equation*}
        \sum_{n \ge 1} \frac{1}{\|(f^n)'(f^N(s))\|_R} \le \sum_{n \ge 1} \left(1+\eta\right)^{-n}<+\infty.
    \end{equation*}
\end{proof}

\section{Transfer operator}\label{sec: transfer operator}
From now on, we assume that $f\in\mathcal{S}$ and $J(f)$ has positive Lebesgue measure. By Proposition \ref{prop: dynamical properties}, we may assume that $P(f) \cap F(f)$ is attracted by attracting fixed points $p_1, \ldots, p_M$ of $f$. Since $f \in \mathcal{S}$, it has infinitely many repelling fixed points by \cite{Ben16, EL85, LZ98}. Up to an affine conjugacy, we may assume that $0$ and $1$ are repelling fixed points of $f$. 

For $g$ measurable on $\mathbb{C}$, define the \emph{transfer operator} by
\begin{equation}\label{eq: transfer operator}
    \mathcal{R}g(z)=\sum_{f(w)=z} \frac{g(w)}{(f'(w))^2}.
\end{equation}
Put 
$$\|g\|=\int_{J(f)} |g| dS,$$
where $S$ is the Lebesgue measure on $\mathbb{C}$. 
\begin{lemma}\label{lm: boundedness of transfer}
    $\|\mathcal{R} g\| \le \|g\|$. Thus $\mathcal{R}: L^1(J(f)) \to L^1(J(f))$ is a bounded linear operator with $\|\mathcal{R}\| \le 1$. 
\end{lemma}
\begin{proof}
    Choose a Jordan arc $\delta$ tending to $\infty$, passing through all $s \in \sing{f}$. Put $\Omega=\mathbb{C} \setminus \delta$. Let $U_j$ be the components of $f^{-1}(\Omega)$. Then there are inverse branches $F_j: \Omega \to U_j$ of $f$, since $\Omega$ contains no singular values of $f$. Since $J(f)$ is completely invariant, for every $g \in L^1(J(f))$, we have 
    \begin{equation*}
        \begin{split}
            \int_{U_j \cap J(f)} |g(w)| dS & = \int_{F_j(\Omega) \cap J(f)} |g(w)|dS \\
            & = \int_{\Omega \cap J(f)} |g(F_j(z))| |F'_j(z)|^2 dS \\
            & = \int_{\Omega \cap J(f)} \frac{|g(F_j(z))|}{|f'(F_j(z))|^2} dS.
        \end{split}
    \end{equation*}
    Thus 
    \begin{equation*}
        \begin{split}
            \int_{\bigcup_j (U_j \cap J(f))} |g(w)| dS & =\int_{\Omega \cap J(f)} \sum_{j} \frac{|g(F_j(z))|}{|f'(F_j(z))|^2} dS \\
            & =\int_{\Omega \cap J(f)} \sum_{f(w)=z} \frac{|g(w)|}{|f'(w)|^2} \\
            & \ge \int_{\Omega \cap J(f)} |\mathcal{R}g(z)| dS.
        \end{split} 
    \end{equation*}
    Since $J(f) \setminus \bigcup_j U_j$ and $J(f) \setminus \Omega$ have zero measure, we conclude that $\mathcal{R}g \in L^1(J(f))$ and $\|\mathcal{R}g\| \le \|g\|$, i.e. $\|\mathcal{R}\| \le 1$. 
\end{proof}

For $\mu \in L^{\infty}(J(f))$, the \emph{Beltrami operator} is defined as
\begin{equation}\label{eq: Beltrami operator}
    B_f \mu(z)=\mu(f(z)) \frac{\overline{f'(z)}}{f'(z)}.
\end{equation}
The lemma below is a simple consequence of \eqref{eq: Beltrami operator}.
\begin{lemma}\label{lm: Beltrami is isometry}
    $B_f: L^{\infty}(J(f)) \to L^{\infty}(J(f))$ is an isometry. 
\end{lemma}

As a matter of fact, one can check that $\mathcal{R}: L^1(J(f)) \to L^1(J(f))$ and $B_f: L^{\infty}(J(f)) \to L^{\infty}(J(f))$ are dual to each other.  
\begin{lemma}\label{lm: duality}
    Let $g \in L^1(J(f))$, $\mu \in L^{\infty}(J(f))$. Then 
    $$\int_{J(f)} (\mathcal{R}g) \cdot \mu dS=\int_{J(f)} g \cdot (B_f \mu) dS.$$
\end{lemma}
\begin{proof}
    Let $\Omega$, $U_j$, $F_j: U_j \to \Omega$ be as in the proof of Lemma \ref{lm: boundedness of transfer}. Then the change of variable gives
    \begin{equation*}
        \begin{split}
            \int_{J(f)} (\mathcal{R} g(z)) \cdot \mu(z) dS(z) & = \int_{J(f) \cap \Omega} \sum_j g(F_j(z)) F'_j(z)^2 \mu(z) dS(z) \\
            & = \sum_j \int_{J(f) \cap \Omega} g(F_j(z)) F'_j(z)^2 \mu(z) dS(z) \\
            & = \sum_j \int_{J(f) \cap U_j} g(w) \mu(f(w)) \frac{|f'(w)|^2}{f'(w)^2} dS(w) \\
            & = \sum_j \int_{J(f) \cap U_j} g(w) \mu(f(w)) \frac{\overline{f'(w)}}{f'(w)} dS(w) \\
            & = \int_{\bigcup_j (U_j \cap J(f))} g(w) \mu(f(w)) \frac{\overline{f'(w)}}{f'(w)} dS(w) \\
            & = \int_{J(f)} g(w) \cdot (B_f \mu(w)) dS(w).
        \end{split}
    \end{equation*}
\end{proof}

\section{Action on rational kernels}\label{sec: action on kernels}
In this section, we consider transfer operator acting on rational functions with simple poles. 

For $a \in \mathbb{C} \setminus \{0,1\}$, define 
$$\gamma_a(z)=\frac{a(a-1)}{z(z-1)(z-a)}=\frac{a-1}{z}-\frac{a}{z-1}+\frac{1}{z-a},$$
which has $0,1$ and $a$ as simple poles. It is easy to see that $\gamma_a$ is absolutely integrable on $\mathbb{C}$. We estimate $\|\gamma_a\|$, which will be needed in \S \ref{sec: pushforward gamma_a to singular orbits}. 
\begin{lemma}\label{lm: estimate L1 norm}
    There are constants $C_1>1$, $C_2>0$ such that for $|a|>C_1$, 
    \begin{equation}\label{eq: estimate L1 norm}
        \|\gamma_a\| \le C_2 |a| \log |a|. 
    \end{equation}
\end{lemma}
\begin{proof}
    In fact, we will show that 
    $$\int_{\mathbb{C}} |\gamma_a(z)| dS \le C_2 |a| \log |a|.$$
    For $|a|>4$, the disks 
    $$D_0=D\left(0,\frac{1}{4}\right), \quad D_1=D\left(1,\frac{1}{4}\right), \quad D_a=D\left(a,\frac{1}{4}\right)$$
    are pairwise disjoint. Consider the partition of $\mathbb{C}$:
    \begin{equation*}
        \begin{split}
            & E_1=D_0 \cup D_1 \cup D_a,\\
            & E_2=\left\{|z| \le \frac{|a|}{2}: z \notin E_1 \right\}, \\
            & E_3=\left\{\frac{|a|}{2} <|z|< 2|a|: z \notin E_1\right\},\\
            & E_4=\left\{|z| \ge 2|a|\right\}.
        \end{split}
    \end{equation*}
    
    For $z \in D_0$, we have $|z-1| \ge 1/2$ and $|z-a| \ge |a|-1/4 \ge |a|/2$. Thus 
    $$|\gamma_a(z)| \le \frac{4|a-1|}{|z|}$$
    and 
    $$\int_{D_0} |\gamma_a(z)| dS \le 4 |a-1| \int_{D_0} \frac{dS}{|z|} =O(|a|) \quad \text{ as } \quad a \to \infty. $$
    Similarly, we have 
    $$\int_{D_1} |\gamma_a(z)| dS \le \frac{4}{3} \frac{|a||a-1|}{|a-1|-1/4} \int_{D_1} \frac{dS}{|z-1|}=O(|a|) ,$$
    and 
    $$\int_{D_a} |\gamma_a(z)| dS \le  \frac{|a||a-1|}{(|a-1|-1/2)(|a|-1/2)} \int_{D_a} \frac{dS}{|z-a|}=O(1) \quad \text{ as } \quad a \to \infty.$$
    Therefore, we have 
    \begin{equation}\label{eq: E_1 estimate}
        \int_{E_1} |\gamma_a(z)| dS =O(|a|) \quad \text{ as } \quad a \to \infty.
    \end{equation}

    For $z \in E_2$ we ahve $|z| \le |a|/2$, and thus $|z-a| \ge |a|-|z| \ge |a|/2$. So, 
    $$|\gamma_a(z)| \le \frac{2|a-1|}{|z||z-1|}.$$
    Put $E_{2,1}:=\{z \in E_2: |z| < 2\}$ and $E_{2,2}:=\{z \in E_2: |z| \ge 2\}$. For $z \in E_{2,1}$, $|z| \ge 1/4$, $|z-1| \ge 1/4$. Then 
    $$\int_{E_{2,1}} |\gamma_a(z)| dS \le 2|a-1| \int_{E_{2,1}} \frac{dS}{|z||z-1|} \le 128\pi|a-1|=O(|a|) \quad \text{ as } \quad a \to \infty.$$
    For $z \in E_{2,2}$, $|z-1| \ge |z|/2$. Thus 
    $$\int_{E_{2,2}} |\gamma_a(z)| dS \le 4|a-1| \int_{E_{2,2}} \frac{dS}{|z|^2} =O(|a|\log |a|) \quad \text{ as } \quad a \to \infty.$$
    Therefore, we have 
    \begin{equation}\label{eq: E_2 estimate}
        \int_{E_2} |\gamma_a(z)| dS =O(|a| \log |a|) \quad \text{ as } \quad a \to \infty.
    \end{equation}

    For $z \in E_3$, we have $|z| \ge |a|/2$ and $|z-1| \ge |a|/4$. Thus 
    $$|\gamma_a(z)| \le \frac{8|a-1|}{|z-a|}.$$
    Since $E_3 \subset D(a,3|a|)$, we have 
    \begin{equation}\label{eq: E_3 estimate}
        \int_{E_3} |\gamma_a(z)| dS \le 8|a-1| \int_{D(a, 3|a|)} \frac{dS}{|z-a|}=O(|a|) \quad \text{ as } \quad a \to \infty.
    \end{equation}

    For $z \in E_4$, $|z-a| \ge |z|-|a| \ge |z|/2$ and $|z-1| \ge |z|/2$. Thus 
    $$|\gamma_a(z)| \le \frac{4|a||a-1|}{|z|^3}.$$
    We have 
    \begin{equation}\label{eq: E_4 estimate}
        \int_{E_4} |\gamma_a(z)| dS \le 4|a||a-1| \int_{E_4} \frac{dS}{|z|^3}=O(|a|) \quad \text{ as } \quad a \to \infty.
    \end{equation}

    By \eqref{eq: E_1 estimate}, \eqref{eq: E_2 estimate}, \eqref{eq: E_3 estimate} and \eqref{eq: E_4 estimate}, we conclude that 
    $$\int_{\mathbb{C}} |\gamma_a(z)| dS=O(|a|\log|a|) \quad \text{ as }\quad a \to \infty,$$
    and thus \eqref{eq: estimate L1 norm} follows.
\end{proof}

Let $X \subset \mathbb{C}$ be a finite set, and $Q(X)$ the space of rational quadratic differentials $q=q(z)dz^2$ with at most simple poles at $X \cup \{\infty\}$. In other words, the coefficient $q(z)$ is a rational function with the asymptotic behavior $q(z)=O(z^{-3})$ as $z \to \infty$. In the following, we do not distinguish $q \in Q(X)$ with its coefficient $q(z)$ when it is clear from the context.

\begin{lemma}[\cite{gardiner}, pp.27-28]\label{lm: finite dimensional quadratic differential space}
    $Q(X)$ is a finite dimensional vector space over $\mathbb{C}$ of dimension $\max \{\#X-2, 0\}$.
\end{lemma}
\begin{proof}
    For any $q=q(z) dz^2 \in Q(X)$, the partial fractional decomposition of $q(z)$ gives that 
    $$q(z)=\sum_{a \in X} \frac{c(a)}{z-a}+p(z),$$
    where $c(a) \in \mathbb{C}$, $p(z)$ is a polynomial. Since $q(z)=O(z^{-3})$ as $z \to \infty$, $p(z)$ must be identically zero. And the coefficients $c(a)$ satisfy
    $$\sum_{a \in X} c(a)=0, \qquad \sum_{a \in X} a c(a)=0.$$
\end{proof}

\begin{lemma}\label{lm: transfer into quadratic differentials}
    $\mathcal{R} \gamma_a \in Q\left(\sing{f} \cup \{0,1,f(a)\}\right)$.
\end{lemma}
\begin{proof}
    By \eqref{eq: transfer operator}, 
    $$\mathcal{R} \gamma_a(z)=\sum_{f(w)=z} \frac{\gamma_a(w)}{(f'(w))^2}.$$ 
    Hence for $z \in \mathbb{C}$, $\mathcal{R}\gamma_a(z)=\infty$ if and only if $\gamma_a(w)=\infty$ or $f'(w)=0$ for some $w \in f^{-1}(z)$. Thus $z=0,1, f(a)$ or $z \in \sing{f}$. 

    By Lemma \ref{lm: boundedness of transfer}, $\|\mathcal{R} \gamma_a\| \le \|\gamma_a\|$. Thus the poles of $\gamma_a$ are simple poles. Otherwise, $\mathcal{R} \gamma_a$ will not be integrable on $J(f)$. 

    For the point $\infty$, consider $\xi(z)=\mathcal{R}\gamma_a(1/z)$. It is enough to show that $0$ is at most a simple pole of $\xi$. Again by Lemma \ref{lm: boundedness of transfer}, $\mathcal{R} \gamma_a \in L^1(J(f))$. Hence,
    \begin{equation*}
        \begin{split}
            \int_{|z|>1/\epsilon} |\mathcal{R} \gamma_a(z)| dS & =\int_{D(0,\epsilon)} \frac{|\mathcal{R} \gamma_a(1/\zeta)|}{|\zeta^4|} dS \\
            & = \int_{D(0,\epsilon)} \frac{|\xi(\zeta)|}{|\zeta|^4} dS \\
            & = \int^{2\pi}_{0} \int^{\epsilon}_{0}  \frac{|\xi(re^{i\theta})|}{r^3} dr d\theta<+\infty.
        \end{split}
    \end{equation*}
    Thus $|\xi(\zeta)|=O(\zeta^3)$ as $\zeta \to 0$, i.e. $\mathcal{R} \gamma_a(z)=O(z^{-3})$ as $z \to \infty$. 
\end{proof}

\begin{lemma}\label{lm: image of R_J}
    Let $a \in \mathbb{C} \setminus \{0,1\}$. If $a$ is not a critical point of $f$ and $f(a) \neq 0,1$, then 
    \begin{equation}\label{eq: error in Q(S)}
        E_a=\mathcal{R} \gamma_a-\frac{\gamma_{f(a)}}{f'(a)} \in Q(\sing{f} \cup \{0,1\}). 
    \end{equation}
\end{lemma}
\begin{proof}
    If $a$ is not a critical point of $f$ and $f(a) \neq 0,1$, then $E_a \in Q(\sing{f} \cup \{0,1,f(a)\})$. We show that $f(a)$ is not a pole of $E_a$. Indeed, consider a sufficiently small disk $D(f(a), \epsilon)$, on which there is a branch $\psi$ of $f^{-1}$ sending $f(a)$ to $a$. Moreover, we may assume that $D(a, \epsilon') \subset \psi(D(f(a), \epsilon))$. We have   
    \begin{equation*}
    \begin{split}
        \mathrm{Res}(\mathcal{R} \gamma_a, f(a)) & = \frac{1}{2\pi i} \int_{|z-f(a)|=\epsilon} \sum_{f(w)=z} \frac{\gamma_a(w)}{(f'(w))^2} dz \\
        & = \frac{1}{2\pi i} \int_{|z-f(a)|=\epsilon} \frac{\gamma_a(\psi(z))}{(f'(\psi(z)))^2} dz \\
        & = \frac{1}{2\pi i} \int_{|w-a|=\epsilon'} \frac{\gamma_a(w)}{f'(w)} dw \\
        & = \frac{1}{f'(a)}.
    \end{split}
\end{equation*}
Thus \eqref{eq: error in Q(S)} follows. 
\end{proof}
 
For $b \in F(f)$, define 
$$\kappa_b(z)=\frac{\partial }{\partial a} \gamma_a(z) \bigg\vert_{a=b}=\frac{1}{z}-\frac{1}{z-1}+\frac{1}{(z-b)^2}. $$
Since $0,1$ are simple poles of $\kappa_b$ and $b \in F(f)$,  we have that $\kappa_b$ belongs to $L^1(J(f))$ (although it is not integrable on $\mathbb{C}$). Hence $\mathcal{R} \kappa_b$ is well-defined. 

Let $p \in A$ be an attracting fixed point of $f$ with $f'(p) \neq 0$. Taking derivatives with respect to $a$ on both sides of \eqref{eq: error in Q(S)} and valuing at $a=p$, we obtain that 
\begin{equation}\label{eq: transfer-kappa}
    \mathcal{R} \kappa_p=\dot{E}_p+\kappa_p-\frac{f''(p)}{(f'(p))^2} \gamma_p,
\end{equation}
where 
$$\dot{E}_p(z)=\frac{\partial }{\partial a} E_a(z) \bigg |_{a=p}.$$

\begin{lemma}\label{lm: derivative of error in Q(S)}
    $\dot{E}_p \in Q(\sing{f} \cup \{0,1\})$. 
\end{lemma}
\begin{proof}
    By \eqref{eq: transfer-kappa}, 
    $$\dot{E}_p=\mathcal{R} \kappa_p-\kappa_p+\frac{f''(p)}{(f'(p))^2} \gamma_p. $$
    Thus the possible poles of $\dot{E}_p$ are the poles of $\gamma_p$, $\kappa_p$ and $\mathcal{R} \kappa_p$, i.e. $\sing{f} \cup \{0,1,p\}$. By the definition of $\gamma_p$ and $\kappa_p$, and Lemma \ref{lm: transfer into quadratic differentials}, $s \in \sing{f}$, $0$ and $1$ are at most simple poles of $\dot{E}_p$. It remains to show that $p$, which is at most a pole of order $2$, is not a pole of $\dot{E}_p$.
    
    Consider a sufficient small disk $D(p,\epsilon)$, whose closure is disjoint from other possible poles of $\dot{E}_p$, i.e. $\sing{f} \cup \{0,1\}$. On $D(p,\epsilon)$, there is a branch $\psi_p$ of $f^{-1}$ sending $p$ to $p$, and $D(p,\epsilon') \subset \psi_p(D(p,\epsilon))$. For $w \in D(p,\epsilon')$, write $z=f(w)$. We have 
    \begin{equation*}
        z-p=f'(w)(w-p)+O((w-p)^2) \quad \text{ and } \quad  w-p=\psi'_p(z)(z-p)+O((z-p)^2).
    \end{equation*}
    Hence the Laurent series of $\mathcal{R} \kappa_p-\kappa_p$ on $D(p,\epsilon)$ has the principal part 
    \begin{equation}\label{eq: order of pole at p}
        \begin{split}
            \frac{1}{(f'(w))^2}\frac{1}{(w-p)^2}-\frac{1}{(z-p)^2} & = \frac{1}{(f'(w))^2(w-p)^2} \left(1-\frac{1}{1+O((w-p))}\right) \\
            & = \frac{O(1)}{w-p} = \frac{O(1)}{z-p}.
        \end{split}
    \end{equation}
    \eqref{eq: order of pole at p} yields that $p$ is at most a simple pole of $\dot{E}_p$. Similar to the proof of \eqref{eq: error in Q(S)}, one can compute that 
    $$\mathrm{Res}(\dot{E}_p, p)=0.$$
    In other words, $\dot{E}_p$ is holomorphic at $p$. Therefore, $\dot{E}_p \in Q(\sing{f} \cup \{0,1\})$. 
\end{proof}

\section{Push-forward of $\gamma_a$ to singular orbits}\label{sec: pushforward gamma_a to singular orbits}

Recall that $A=\{p_1, \ldots, p_M\}$ are attracting fixed points of $f$. Put 
$$A_{g}=\left\{p \in A: f'(p) \neq 0\right\} \quad\text{and}\quad A_{s}=\left\{p \in A: f'(p)=0\right\},$$
which are the set of geometrically attracting fixed points and superattracting fixed points of $f$ respectively. Let $Z=A \cup \sing{f}$. We will push quadratic differentials in \S \ref{sec: action on kernels} forward to the orbits of $a \in Z$. 

For $a \in Z$, put
$$a_n=f^n(a), \quad D_n=(f^n)'(a).$$
Let $\tau_a$ be the first return time of $a$ to $Z$; i.e.,
$$\tau_a=\min\left\{n \ge 1: a_n \in Z\right\}.$$
Put $\tau_a=\infty$ if $a_n \notin Z$ for all $n \ge 1$. 

\subsection{Finite return time}\label{ss: finite return time}
Let $a \in Z$ with $\tau_a<\infty$. In this case, either $a \in A$ or $a_n \in \sing{f}$ for some $n \ge 1$. Define 
\begin{equation}\label{eq: q_a with finite tau_a}
    q_a=\sum_{n=0}^{\tau_a-1} \frac{\gamma_{a_n}}{D_n}. 
\end{equation}
In particular, $q_p=\gamma_p$ for $p \in A$. Since the summation in \eqref{eq: q_a with finite tau_a} is finite, it is easy to verify the following lemma.
\begin{lemma}\label{lm: integrable and holomorphic}
    $q_a \in L^1(J(f))$ and is holomorphic on $\mathbb{C} \setminus (\{a_n: 0 \le n <\tau_a\} \cup \{0,1\})$.
\end{lemma}

\subsection{Escaping orbits without returns}\label{ss: escaping orbits without returns}
Let $a \in \sing{f} \cap I(f)$ with $\tau_a=\infty$. Define
\begin{equation}\label{eq: q_a with escaping a}
    q_a=\sum_{n \ge 0} \frac{\gamma_{a_n}}{D_n}.
\end{equation}
\begin{lemma}\label{lm: convergence for escaping a}
    The series \eqref{eq: q_a with escaping a} converges in $L^1(J(f))$, and converges locally uniformly on $\mathbb{C}$. Therefore, $q_a$ is holomorphic on $\mathbb{C} \setminus \{0,1\} \cup \{a_n: n \ge 0\}$, and has poles at $0,1, a_n$, $n \ge 0$.
\end{lemma}
\begin{proof}
    First we show that $q_a$ converges in $L^1(J(f))$. Since $a_n \to \infty$, there exists $N' \ge N$ such that $|a_n| \ge \max\{C_1, e^{4\pi(1+\eta)}R, R^2\}$ for $n \ge N'$, where $N$ is from \S \ref{ss: logarithmic transform}, and $C_1$ is from Lemma \ref{lm: estimate L1 norm}. It is sufficient to consider the series 
    $$\sum_{n \ge N'} \frac{\gamma_{a_n}}{D_n}.$$
    By \eqref{eq: estimate L1 norm}, we have 
    \begin{equation*}
        \begin{split}
            \left\| \sum_{n \ge N'} \frac{\gamma_{a_n}}{D_n} \right\| & \le \sum_{n \ge N'} \frac{\|\gamma_{a_n}\|}{|D_n|}  \le \sum_{n \ge N'} \frac{C_2 |a_n| \log |a_n|}{|D_n|}.
        \end{split}
    \end{equation*}
    Similar to the proof of Lemma \ref{lm: summable with respect to hyperbolic metric}, we have, for $n \ge 0$,  
    \begin{equation*}
        \begin{split}
            \frac{|D_{N'+n}|}{|a_{N'+n}| \log |a_{N'+n}|} & = \frac{|(f^n)'(a_{N'})||(f^{N'})'(a)|}{|a_{N'+n}|\log |a_{N'+n}|} \\
            & \ge |(f^{N'})'(a)| \prod_{k=0}^{n-1} \frac{1}{4\pi} \frac{|a_{N'+k+1}|}{|a_{N'+k}|} \log \frac{|a_{N'+k+1}|}{R} \\
            & \ge \frac{|(f^{N'})'(a)|}{4\pi |a_{N'}|} \frac{\log |a_{N'+n}|-\log R}{\log |a_{N'+n}|}\prod_{k=1}^{n-1} \frac{1}{4\pi} \log \frac{|a_{N'+k}|}{R} \\
            & \ge \frac{|(f^{N'})'(a)|}{8\pi |a_{N'}|} \left( 1+\eta\right)^{n-1}.
        \end{split}
    \end{equation*}
    Thus 
    \begin{equation}\label{eq: L1 converges}
        \left\|\sum_{n \ge N'} \frac{\gamma_{a_n}}{D_n} \right\| \le \frac{8\pi C_2 |a_{N'}|}{|(f^{N'})'(a)|} \sum_{n \ge 0} (1+\eta)^{1-n} <+\infty.
    \end{equation}
    Note that $\log |a_n| \ge 1$ for $n \ge N'$. Therefore, the procedure above implies the convergence of the series 
    $$\sum_{n \ge 0} \frac{|a_n|}{|D_n|}.$$

    Then we prove that $q_a$ converges locally uniformly on $J(f)$. Since $a_n \to \infty$, there exists $N'' \ge N$ such that $|a_n| \ge \max \{e^{4\pi(1+\eta)}R, 5\}$ for $n \ge N''$. We consider the series 
    $$\sum_{n \ge N''} \frac{\gamma_{a_n}}{D_n}. $$
    
    For $z \in D(0,1/4)$, $|z-1| \ge 3/4$, $|z-a_n| \ge |a_n|-1/4 \ge |a_n|/2$. Thus 
    $$|z\gamma_{a_n}(z)| \le \frac{|a_n|(|a_n|+1)}{(3/4) \cdot (|a_n|/2)} \le \frac{16|a_n|}{3}.$$
    Hence 
    \begin{equation*}
        \left|\sum_{n \ge N''} \frac{z \gamma_{a_n}(z)}{D_n} \right| \le \frac{16}{3} \sum_{n \ge N''} \frac{|a_n|}{|D_n|},
    \end{equation*}
    which converges by the discussion below \eqref{eq: L1 converges}. This also yields the uniform convergence of 
    $$\sum_{n \ge N''} \frac{\gamma_{a_n}}{D_n}$$
    in $D(0,1/4)$.

    For $z \in D(1,1/4)$, $|z| \ge 3/4$, $|z-a_n| \ge |a_n|-5/4 \ge |a_n|/2$. Thus 
    $$|(z-1) \gamma_{a_n}(z)| \le \frac{2|a_n|^2}{(5/4)(|a_n|/2)} \le \frac{16}{5} |a_n|. $$
    This gives the uniform convergence of 
    $$\sum_{n \ge N''} \frac{(z-1) \gamma_{a_n}(z)}{D_n}$$
    in $D(1,1/4)$. 
    
    Now let $K \subset \mathbb{C}$ be compact with $K \cap \overline{D(0,1/4) \cup D(1,1/4)}=\varnothing$. Suppose that $K \subset D(0,R')$. Since $a_n \to \infty$, there is $N''' \ge N$ such that $|a_n| \ge \max\{e^{4\pi(1+\eta)}R, 2R''\}$. Then for $z \in K$, $n \ge N'''$, $|z-a_n| \ge |a_n|-|z| \ge |a_n|/2$. Hence 
    $$|\gamma_{a_n}(z)| \le 64|a_n|. $$
    This implies that 
    $$\sum_{n \ge N'''} \frac{\gamma_{a_n}}{D_n}$$
    converges uniformly in $K$. 

    Therefore, $q_a$ converges locally uniformly on $\mathbb{C}$. By Weierstrass's Theorem, $q_a$ is holomorphic on $\mathbb{C} \setminus (\{0,1\} \cup \{a_n: n \ge 0\})$ and has poles at these points. 
\end{proof}

\subsection{Orbits attracted by geometrically attracting fixed points}\label{ss: orbits attracted by geometrically attracting fixed point}
Let $a \in \sing{f}$ with $a_n \to p \in A_g$. Put $\lambda=f'(p)$. Define 
\begin{equation}\label{eq: q_a with geometrically attracted a_n}
    G_n=\gamma_{a_n}-\gamma_p-(a_n-p) \kappa_p, \quad q_a=\sum_{ n \ge 0} \frac{G_n}{D_n}.
\end{equation}

\begin{lemma}\label{lm: convergence for geometrically attracted}
    $q_a$ converges in $L^1(J(f))$ and converges locally uniformly on $\mathbb{C } \setminus \overline{\{a_n: n \ge 0\}}$. Therefore, $q_a$ is holomorphic on $\mathbb{C} \setminus \overline{\{a_n: n \ge 0\}}$.
\end{lemma}
\begin{proof}
    First we show that $q_a$ converges in $L^1(J(f))$. Let $\varphi_p: U_p \to D(0, r_p)$ be the Koenigs coordinate at $p$, satisfying $\varphi_p(p)=0$ and $\varphi_p \circ f(z)=\lambda \varphi_p(z)$, where $U_p$ is a neighborhood of $p$. We may assume that $a_n \in U_p$ and $\varphi_p(a_n) \in D(0,r_p/2)$ for $n \ge 0$. Then by Koebe's distortion theorem (e.g., \cite{Pom92}, Theorem 1.3), there exists a constant $C_3>0$ such that  
    \begin{equation}\label{eq: geometrically attracting distortion}
        |a_n-p| \le C_3 |\lambda|^n, \quad \frac{|\lambda|^n}{C_3} \le |D_n| \le C_3 |\lambda|^n.
    \end{equation}

    By the definitions of $\gamma_a$ and $\kappa_b$, we have 
    \begin{equation*}
        G_n(z)=\frac{(a_n-p)^2}{(z-a_n)(z-p)^2}. 
    \end{equation*}
    Since $a_n \in F(f)$ and $p \in F(f)$, $G_n$ is absolutely integrable on $J(f)$. Similar to the proof of \eqref{eq: estimate L1 norm}, there exists a constant $C_4$ such that  
    \begin{equation}\label{eq: G-n L1}
        \|G_n\| \le C_4 |a_n-p|^2 \quad \text{ as } \quad n \to \infty.
    \end{equation}

    Now \eqref{eq: geometrically attracting distortion} and \eqref{eq: G-n L1} give that 
    \begin{equation*}
        \left\| \sum_{ n \ge 0} \frac{G_n}{D_n} \right\| \le \sum_{n \ge 0} \frac{\|G_n\|_{J(f)}}{|D_n|} \le \sum_{n \ge 0} C_3 C_4 |\lambda|^n<+\infty.
    \end{equation*}

    Then we prove that $q_a$ converges locally uniformly on $\mathbb{C} \setminus \overline{\{a_n: n \ge 0\}}$. Let $K$ be a compact set disjoint from $\overline{\{a_n: n \ge 0\}}$. Then there is $\delta_p$ such that $\inf\{d(a_n, K): n \ge 0\} \ge \delta_p$. Thus for $z \in K$, 
    $$|G_n(z)| \le \frac{|a_n-p|^2}{\delta_p^3}. $$
    Hence, we have
    $$|q_a(z)| \le \sum_{n \ge 0} \frac{C_3C_4 |\lambda|^n}{\delta_p^3}<+\infty, $$
    i.e. $q_a$ converges uniformly on $K$. And $q_a$ is holomorphic on $\mathbb{C} \setminus \overline{\{a_n: n \ge 0\}}$ by Weierstrass's Theorem.  
\end{proof}

\subsection{Orbits attracted by superattracting fixed points}\label{ss: orbits attracted by superattracting fixed point}
Let $a \in \sing{f} \cap F(f)$ with $a_n \to p \in A_s$. Define 
\begin{equation}\label{eq: q_a with superattracting a_n}
    G_n=\gamma_{a_n}-\gamma_p, \quad q_a=\sum_{n \ge 0} \frac{G_n}{D_n}.
\end{equation}

\begin{lemma}\label{lm: convergence for superattracting}
    $q_a$ converges in $L^1(J(f))$ and converges locally uniformly on $\mathbb{C} \setminus (\overline{\{a_n: n \ge 0\}} \cup \{0,1\})$. Therefore, $q_a$ is holomorphic on $\mathbb{C} \setminus (\{0,1\} \cup \overline{\{a_n: n \ge 0\}})$ and has $0,1$ as simple poles. 
\end{lemma}
\begin{proof}
    First we show that $q_a$ converges in $L^1(J(f))$. Let $\varphi_p: U_p \to D(0,r_p)$ be the B\"ottcher coordinate at $p$, satisfying $\varphi_p(p)=0$, $\varphi_p \circ f(z)=\varphi_p(z)^d$, where $U_p$ is a neighborhood of $p$ and $d \ge 2$ is an integer. Again we may assume that $a_n \in U_p$ and $\varphi_p(a_n) \in D(0,r_p/2)$ for all $n \ge 0$. 

    For $z \in \mathbb{C} \setminus (\{0,1\} \cup \overline{\{a_n: n \ge 0\}})$, we have 
    $$G_n(z)=\gamma_{a_n}(z)-\gamma_p(z)=\frac{a_np(p-a_n)}{z(z-1)(z-a_n)(z-p)}+\frac{(p-a_n)(1-(a_n+p))}{(z-1)(z-a_n)(z-p)}.$$
    This implies that $G_n$ is in fact absolutely integrable on $\mathbb{C}$. Since $a_n \to p$, there exists a constant $C_5>0$ such that 
    \begin{equation}\label{eq: G-n L1 on J(f)}
        \|G_n\| \le \|G_n\|_{\mathbb{C}} \le C_5 |a_n-p|. 
    \end{equation}

    By the definition of B\"ottcher coordinate $\varphi_p$, we have 
    $$\varphi_p \circ f^n(z)=\varphi_p(z)^{d^n}. $$
    Taking derivative on both sides gives 
    \begin{equation}\label{eq: derivative of Bottcher coordinate}
        \begin{split}
            (f^n)'(z) & =d^n \cdot \varphi_p(z)^{d^n-1} \cdot \frac{\varphi'_p(z)}{\varphi'_p(f^n(z))} \\
            & = d^n \cdot \frac{\varphi'_p(z)}{\varphi'_p(f^n(z))} \cdot \frac{\varphi_p \circ f^n(z)}{\varphi_p(z)}.
        \end{split}
    \end{equation}
    By Koebe's distortion theorem, valuing $z=a$ in \eqref{eq: derivative of Bottcher coordinate}, we conclude that there exists a constant $C_6>0$ such that 
    \begin{equation}\label{eq: D_n estimate}
        |D_n| \ge C_6 d^n|a_n-p|. 
    \end{equation}
    By \eqref{eq: G-n L1 on J(f)} and \eqref{eq: D_n estimate}, we have 
    \begin{equation*}
        \left\| q_a \right\| \le \sum_{n \ge 0} \frac{\|G_n\|}{|D_n|} \le \sum_{n \ge 0} \frac{C_5}{C_6 d^n}<+\infty.
    \end{equation*}

    Then we show that $q_a$ converges locally uniformly, and $0,1$ are poles of $q_a$. In fact, we will show that $r_a(z)=z(z-1)q_a(z)$ converges locally uniformly on $\mathbb{C} \setminus \overline{\{a_n: n \ge 0\}}$. Let $K \subset \mathbb{C}$ be compact and disjoint from $\overline{\{a_n: n \ge 0\}}$. Then there exists $\delta_p>0$ such that 
    $$\inf \{d(a_n, K): n \ge 0\}>\delta_p. $$
    This also implies that $d(p,K)>\delta_p$ since $a_n \to p$. Then there exists a constant $C_7>0$ such that for $z \in K$, 
    \begin{equation}\label{eq: G_n pointwise}
        |z(z-1)G_n(z)| \le C_7 |a_n-p|.    
    \end{equation}
    Thus by \eqref{eq: D_n estimate} and \eqref{eq: G_n pointwise}, 
    $$|r_a(z)| \le \sum_{n \ge 0} \frac{|z(z-1)G_n(z)|}{|D_n|} \le \sum_{n \ge 0} \frac{C_7}{C_6 d^n} <+\infty.$$

    This gives the uniform convergence of $r_a$ on $K$. Therefore, $r_a$ converges locally uniformly on $\mathbb{C} \setminus \overline{\{a_n: n \ge 0\}}$ and is holomorphic by Weierstrass's theorem. Furthermore, $q_a$ is holomorphic on $\mathbb{C} \setminus (\{0,1\} \cup \overline{\{a_n: n \ge 0\}})$ and $0,1$ are simply poles of $q_a$. 
\end{proof}

\section{Abscence of invariant line field}\label{sec: NILF}
Now we are ready to prove Theorem \ref{thm: NILF}. Suppose by contradiction that $\mu=\mu(z) d \bar{z}/dz$ is an $f$-invariant line field. Then $|\mu(z)|=1$ on a subset $U$ of $J(f)$ of positive measure, and $\mu(z)=0$ for a.e. $z \in F(f)$. The invariance of $\mu$ gives that 
$$\int_{J(f)} \phi \cdot \mu dS=\int_{J(f)} \phi \cdot (B_J\mu) dS, $$
where $\phi \in L^1(J(f))$ is an arbitrary test function. By Lemma \ref{lm: duality}, we have 
\begin{equation}\label{eq: integral =0}
    \int_{J(f)} (\mathcal{R}-\mathrm{Id})\phi \cdot \mu dS=0.    
\end{equation}

Put $\Delta=\mathcal{R}-\mathrm{Id}$, which is a bounded linear self-operator on $L^1(J(f))$ by Lemma \ref{lm: boundedness of transfer}. Define 
\begin{equation*}
    \begin{split}
        I_\mu: L^1(J(f)) & \to \mathbb{C} \\
        \phi & \mapsto \int_{J(f)} \phi \cdot \mu dS,        
    \end{split}
\end{equation*}
which gives a bounded linear functional on $L^1(J(f))$ with $\|I_{\mu}\|=\|\mu\|_{\infty}=1$. Then \eqref{eq: integral =0} implies that the image of $L^1(J(f))$ under $\Delta$ is contained in $\mathrm{ker} \; I_{\mu}$. In particular, for every $q_a$, $a \in Z$ and every $\kappa_p$, $p \in A_g$, $\Delta q_a$, $\Delta \kappa_p \in \mathrm{ker} \; I_{\mu}$. 

Consider the subspaces of $L^1(J(f))$:
\begin{equation*}
    \begin{split}
        & X_1=\mathrm{span}\left(\{\gamma_a: a \in Z\} \cup \{\kappa_p: p \in A_g\}\right), \\
        & X_2=\mathrm{span}\left(\{q_a: a \in Z\} \cup \{\kappa_p: p \in A_g\}\right).
    \end{split}
\end{equation*}
The discussion above gives
\begin{equation}\label{eq: image in kernel}
    \Delta X_2 \subset \mathrm{ker} \; I_{\mu}.
\end{equation}

\begin{lemma}\label{lm: Q(Z, 0,1) in X_1}
    $Q(Z \cup \{0,1\})=\mathrm{span}(\{\gamma_a: a \in Z\})$. Hence $Q(Z \cup \{0,1\}) \subset X_1$.  
\end{lemma}
\begin{proof}
    Recall that $Q(Z \cup \{0,1\})$ consists of rational quadratic differentials $q=q(z)dz^2$, of which $Z \cup \{0,1\}$ are at most simple poles, and $q(z)=O(z^{-3})$ as $z \to \infty$. Since $0,1 \notin Z$, by Lemma \ref{lm: finite dimensional quadratic differential space}, $\mathrm{dim} \; Q(Z \cup \{0,1\})=\#Z$.
    
    On the other hand, $\{\gamma_a: a \in Z\}$ is linearly independent since $a \in Z$ are distinct, which consists of exactly $\# Z$ vectors. Thus it forms a base of $Q(Z \cup \{0,1\})$, i.e. 
    $$Q(Z \cup \{0,1\}) =\mathrm{span}(\{\gamma_a: a \in Z\}) \subset X_1.$$
\end{proof}

\begin{lemma}\label{lm: dimension of subspaces}
    $\mathrm{dim} \; X_1=\mathrm{dim} \; X_2=\# Z+\# A_g$. 
\end{lemma}
\begin{proof}
    First we show that the vectors $\{\gamma_a: a \in Z\} \cup \{\kappa_p: p \in A_g\}$ are linearly independent. Suppose there are $c_a \in \mathbb{C}$, $a \in Z$, $k_p$, $p \in A_g$ such that 
    \begin{equation}\label{eq: linear sum 1}
        \sum_{a \in Z} c_a \gamma_a+\sum_{p \in A_g} k_p \kappa_p=0.
    \end{equation}
    Note that $p$ is a pole of order $2$ of $\kappa_p$ and $p \in A_g$ are distinct. Thus $k_p=0$, $kp \in A_g$. Then taking residue on both sides in \eqref{eq: linear sum 1} gives that $c_a=0$, $a \in Z$. Therefore, $\{\gamma_a: a \in Z\} \cup \{\kappa_p: p \in A_g\}$ are linearly independent. And 
    $$\mathrm{dim} \; X_1=\# Z+\#A_g.$$

    Then we show that the vectors $\{q_a: a \in Z\} \cup \{\kappa_p: p \in A_g\}$ are linearly independent. Again assume there are $c_a \in \mathbb{C}$, $a \in Z$, $k_p \in \mathbb{C}$, $p \in A_g$ such that 
    \begin{equation}\label{eq: linear sum 2}
        \sum_{a \in Z} c_a q_a+\sum_{p \in A_g} k_p \kappa_p=0.
    \end{equation}
    Since $a \in Z$ are distinct, taking residue at $a \in Z \setminus A$ in \eqref{eq: linear sum 2} gives that $c_a=0$ for such $a$. Thus \eqref{eq: linear sum 2} reduces to 
    \begin{equation}\label{eq: linear sum 3}
        \sum_{p \in A} c_p \gamma_p+ \sum_{p \in A_g} k_p \kappa_p=0
    \end{equation}
    Note that $p$ is a simple pole of $\gamma_p$ and a pole of order $2$ of $\kappa_p$, and $p \in A$ are distinct. Thus $k_p=0$ for $p \in A_g$. Again taking residue on both sides of \eqref{eq: linear sum 3} gives that $c_p=0$, $p \in A$. Therefore, $\{q_a: a \in Z\} \cup \{\kappa_p: p \in A_g\}$ are linearly independent. And 
    $$\mathrm{dim} \; X_2=\# Z+\# A_g.$$
\end{proof}

\begin{lemma}\label{lm: Delta is injective}
    If $h$ is holomorphic on $\mathbb{C} \setminus (P(f)\cup \{0,1\})$, $h|_{J(f)} \in L^1(J(f))$, and $\Delta h(z)=0$ for a.e. $z \in J(f)$, then $h=0$.
\end{lemma}
\begin{proof}
    Let $h$ be such a function. $\Delta h=0$ implies that $\mathcal{R} h=h$. By Lemma \ref{lm: boundedness of transfer}, 
    $$\|h\|=\|\mathcal{R}h\| \le \int_{J(f)} \sum_{f(w)=z} \frac{|h(w)|}{|f'(w)|^2} dS(z) \le \|h\|. $$
    By the triangle inequality, for every $w \in J(f)$, which is not a critical point, a zero of $h$, a preimage of zero of $h$, or mapped into $P(f)$, 
    $$M(w)=\frac{h(w)}{(f'(w))^2 h(f(w))} \in (0,+\infty).$$
    Let $B$ be the set of points, consisting of critical points, zeros of $h$, preimages of zero of $h$, or mapped into $P(f) \cup \{0,1\}$. Since $B$ is countable, $B$ has zero Lebesgue measure and $\mathbb{C} \setminus B$ is connected. 
    
    Now $M(z)$ is holomorphic on $\mathbb{C} \setminus B$, takes values in $(0,+\infty)$ on a set of positive measure. The Open Mapping Theorem yields that $M \equiv c$ for some $c \in (0,+\infty)$. Therefore, 
    \begin{equation*}
        \begin{split}
            \|h\| & \ge \int_{J(f)} \sum_{f(w)=z} \frac{|h(w)|}{|f'(w)|^2} dS(z) \\
            & =\int_{J(f)} \sum_{f(w)=z} c |h(z)| dS(z)=+\infty
        \end{split}
    \end{equation*}
    since $\# f^{-1}(z)=\infty$ by the Great Picard Theorem, contradicting that $h \in L^1(J(f))$. 
\end{proof}

\begin{corollary}\label{cor: injective on X-2}
    $\Delta$ is injective on $X_2$. 
\end{corollary}
\begin{proof}
    Since every $h \in X_2$ is holomorphic on $\mathbb{C} \setminus (P(f) \cup \{0,1\})$ and belongs to $L^1(J(f))$ by Lemma \ref{lm: integrable and holomorphic}-\ref{lm: convergence for superattracting}, we can apply Lemma \ref{lm: Delta is injective} to $X_2$ to obtain the conclusion.
\end{proof}

\begin{lemma}\label{lm: action on X_2}
    $\Delta X_2=X_1$.
\end{lemma}
\begin{proof}
    First we show that $\Delta X_2 \subset X_1$. It will be sufficient to consider the base vectors $\{q_a: a \in Z\} \cup \{\kappa_p: p \in A_g\}$. 

    For $p \in A_g$, by \eqref{eq: transfer-kappa}, 
    \begin{equation*}
        \Delta \kappa_p=\dot{E}_p-\frac{f''(p)}{(f'(p))^2} \gamma_p.
    \end{equation*}
    By Lemma \ref{lm: derivative of error in Q(S)}, $\dot{E}_p \in X_1$ and $\Delta \kappa_p \in X_1$. 

    \textbf{Case 1. } $a$ is an attracting fixed point. In this case, $q_a=\gamma_a$. By Lemma \ref{lm: transfer into quadratic differentials} and \ref{lm: Q(Z, 0,1) in X_1}, $\mathcal{R} q_a \in Q(Z \cup \{0,1\}) \subset X_1$. Therefore, $\Delta q_a =\mathcal{R} q_a-q_a \in X_1$.

    \textbf{Case 2. } $\tau_a<+\infty$ and $a \notin A$. In this case, $a_{\tau_a-1}$ is a critical point. Then 
    $$\Delta q_a= \sum_{n=0}^{\tau_a-1} \frac{\mathcal{R} \gamma_{a_n}-\gamma_{a_n}}{D_n}. $$
    The possible poles of $\Delta q_a$ are $\{a_n: 0 \le n \le \tau_a\} \cup \sing{f} \cup \{0,1\}$. Computing the residue at $a_n$, $1 \le n \le \tau_a-1$ gives 
    \begin{equation*}
        \begin{split}
            \mathrm{Res}(\Delta q_a, a_n) & =\sum_{k=0}^{\tau_a-1} \frac{1}{D_k}\mathrm{Res}(\mathcal{R} \gamma_{a_k}-\gamma_{a_k}, a_n) \\
            & = \frac{1}{D_{n-1}}\mathrm{Res}(\mathcal{R} \gamma_{a_{n-1}}, a_n) - \frac{1}{D_n} \mathrm{Res}(\gamma_{a_n}, a_n).
        \end{split}
    \end{equation*}
    Similar to the proof of Lemma \ref{lm: image of R_J}, 
    \begin{equation*}
        \begin{split}
            \mathrm{Res}(\Delta q_a, a_n) & =\frac{1}{D_{n-1}} \mathrm{Res}(\mathcal{R} \gamma_{a_{n-1}}, a_n)-\frac{1}{D_n} \mathrm{Res}(\gamma_{a_n}, a_n) \\
            & = \frac{1}{D_{n-1}} \frac{1}{f'(a_{n-1})} -\frac{1}{D_n}=0.
        \end{split}
    \end{equation*}
    Thus $a_n$ is not a pole of $\Delta q_a$, i.e. $\Delta q_a \in Q(Z \cup \{0,1\}) \subset X_1$ by Lemma \ref{lm: Q(Z, 0,1) in X_1}. 

    \textbf{Case 3. } $a \in \sing{f} \cap J(f)$ with $\tau_a=\infty$. By the definition \eqref{eq: error in Q(S)} of $E_a$, 
    \begin{equation*}
        \begin{split}
            S_M=\Delta \left(\sum_{n=0}^M \frac{\gamma_{a_n}}{D_n}\right) & = \sum_{n=0}^M \frac{1}{D_n}\left( E_{a_n}+ \frac{\gamma_{a_{n+1}}}{f'(a_n)}-\gamma_{a_n}\right) \\
            & = -\gamma_{a}+\frac{\gamma_{a_{M+1}}}{D_{M+1}}+\sum_{n=0}^{M} \frac{E_{a_n}}{D_n}. 
        \end{split}
    \end{equation*}
    The summation 
    $$\sum_{n=0}^{M} \frac{E_{a_n}}{D_n}$$
    belongs to $X_1$ by \eqref{eq: error in Q(S)}. Thus 
    $$S_M \in X_1. $$
    On the other hand, by Lemma \ref{lm: boundedness of transfer}, 
    \begin{equation*}
        \begin{split}
            \left\| \Delta \left(\sum_{n=M}^{\infty} \frac{\gamma_{a_n}}{D_n}\right) \right\| & \le \sum_{n =M}^{\infty} \frac{\|\mathcal{R} \gamma_{a_n}\|+\|\gamma_{a_n}\|}{|D_n|} \\
            & \le 2\sum_{n =M}^{\infty} \frac{\|\gamma_{a_n}\|}{|D_n|} \to 0 \quad \text{ as }\quad M \to \infty
        \end{split}
    \end{equation*}
    by the summability \eqref{eq: L1 converges}. Since $X_1$ is finite-dimensional, it is closed with respect to the norm $\|\cdot \|$. Therefore, the limit
    $$\Delta q_a=\Delta \left(\sum_{n \ge 0} \frac{\gamma_{a_n}}{D_n}\right) \in X_1.$$

    \textbf{Case 4. } $\tau_a=\infty$ and $a_n \to p \in A_g$. In this case, consider 
    \begin{equation*}
        \begin{split}
            S_M=\Delta \left(\sum_{n=0}^M \frac{G_n}{D_n}\right) & = \sum_{n=0}^M \frac{\Delta \gamma_{a_n}-\Delta \gamma_p-(a_n-p) \Delta \kappa_p}{D_n} \\
            & = -(\gamma_a-\gamma_p) + \frac{\gamma_{a_{M+1}}-\gamma_p}{D_{M+1}} \\
            & \quad +\sum_{n=0}^M \frac{E_{a_n}-E_p}{D_n}+ \left(\sum_{n=0}^M \frac{a_n-p}{D_n}\right) \Delta \kappa_p, 
        \end{split} 
    \end{equation*}
    which belongs to $X_1$. Similar to Case 3, 
    $$\left\|\Delta \left(\sum_{n =M}^{\infty} \frac{G_n}{D_n} \right) \right\| \to 0 \quad \text{ as } \quad M \to \infty$$
    by the proof of Lemma \ref{lm: convergence for geometrically attracted}. This implies that 
    $$\Delta q_a \in X_1.$$

    \textbf{Case 5. } $\tau_a=\infty$ and $a_n \to p \in A_s$. In this case, 
    \begin{equation*}
        \begin{split}
            S_M=\Delta \left(\sum_{n=0}^M \frac{G_n}{D_n}\right) & =\sum_{n=0}^M \frac{\Delta \gamma_{a_n}-\Delta \gamma_p}{D_n} \\
            & = \left(-\frac{\gamma_{a_{M+1}}}{D_{M+1}}+\sum_{n=0}^M \frac{\mathcal{R} \gamma_{a_n}-\gamma_{a_n}}{D_n}\right) \\
            & \quad +\left(\frac{\gamma_p}{D_{M+1}}+\sum_{n=0}^M \frac{\Delta \gamma_p}{D_n}\right)+\frac{\gamma_{a_{M+1}}-\gamma_p}{D_{M+1}}.
        \end{split}
    \end{equation*}
    Put 
    \begin{equation*}
        \begin{split}
            & A_M=-\frac{\gamma_{a_{M+1}}}{D_{M+1}}+\sum_{n=0}^M \frac{\mathcal{R} \gamma_{a_n}-\gamma_{a_n}}{D_n}, \\
            & B_M=\frac{\gamma_p}{D_{M+1}}+\sum_{n=0}^M \frac{\Delta \gamma_p}{D_n}, \\
            & C_M=\frac{\gamma_{a_{M+1}}-\gamma_p}{D_{M+1}}.
        \end{split}
    \end{equation*}
    Then by computing the residue at $a_n$, $1 \le n \le M$, $A_M \in X_1$. $B_M \in X_1$ as shown in Case 1. By Lemma \ref{lm: convergence for superattracting}, 
    $$\|C_M\| \to 0 \quad \text{ as } \quad M \to \infty. $$
    By the same reason, 
    $$\left\|\Delta \left(\sum_{n =M}^{\infty} \frac{G_n}{D_n} \right) \right\| \to 0 \quad \text{ as } \quad M \to \infty.$$
    This implies that $\{S_M\}$ converges in $L^1(J(f))$. Since $\|C_M\| \to 0$ and the finite-dimensional subspace $X_1$ is closed, the limit 
    $$\Delta q_a \in X_1. $$
    
    Now $\Delta X_2 \subset X_1$. By Lemma \ref{lm: dimension of subspaces} and Corollary \ref{cor: injective on X-2}, $\mathrm{dim} \; \Delta X_2=\mathrm{dim} \; X_2=\mathrm{dim} \; X_1$. Therefore, $\Delta X_2=X_1$. 
\end{proof}

By \eqref{eq: image in kernel} and Lemma \ref{lm: action on X_2}, for $h \in \Delta X_2=X_1$, 
$$\int_{J(f)} \mu \cdot h dS=0.$$
In particular, 
$$\int_{J(f)} \mu \cdot \gamma_a dS=0, \quad a \in Z.$$
Since $\mu=0 $ on $F(f)$, this is equivalent to 
\begin{equation}\label{eq: null for gamma_a}
    \int_{\mathbb{C}} \mu \cdot \gamma_a dS=0, \quad a \in Z.
\end{equation}
Let 
$$\alpha=\alpha(z) \frac{\partial }{\partial z}$$
be a quasiconformal vector field on $\hat{\mathbb{C}}$, satisfying 
$$\bar{\partial} \alpha(z)=\mu(z),$$
in the distributional sense, and  $$\alpha(0)=\alpha(1)=\alpha(\infty)=0. $$

We shall use the generalized Cauchy-Pompeiu formula, due to \cite{Ast17}.
\begin{lemma}[\cite{Ast17}, Proposition 2]\label{lm: generalized Cauchy-Pompeiu}
    Let $\Omega$ be an open domain in $\hat{\mathbb{C}}$ with piecewise smooth boundary, relatively compact in $\hat{\mathbb{C}}$, and $q$ be a meromorphic quadratic differential with simple poles in $P$, where $P$ is a finite subset of $\Omega$. Let $\xi$ be a quasiconformal vector field on $\Omega$, extending continuously to $\partial \Omega$. Then 
    \begin{equation*}
        \int_{\Omega} q \cdot (\overline{\partial }\xi) =\sum_{z \in P} 2\pi i\mathrm{Res}(q \cdot \xi, z)-\int_{\partial \Omega} q \cdot \xi.
    \end{equation*}
\end{lemma}

\begin{lemma}\label{lm: explicit form of alpha}
    For $\zeta \in \mathbb{C} \setminus \{0,1\}$, we have 
    \begin{equation}\label{eq: explicit form}
        \alpha(\zeta)=-\frac{1}{\pi} \int_{\mathbb{C}} \mu(z) \gamma_{\zeta}(z) dS.
    \end{equation}
    Hence $\alpha(\zeta)$ is continuous on $\hat{\mathbb{C}}$.
\end{lemma}
\begin{proof}
    For $\zeta \neq 0,1$, consider $\gamma_{\zeta}$, defined in \S \ref{sec: action on kernels}. Applying Lemma \ref{lm: generalized Cauchy-Pompeiu} to $q=\gamma_{\zeta}(z) dz^2$, $\xi=\alpha$ and $\Omega=\hat{\mathbb{C}}$, with $\partial \hat{\mathbb{C}}=\varnothing$, we have
    \begin{equation*}
        \begin{split}
            \frac{1}{2\pi i}\int_{\hat{\mathbb{C}}} q \cdot (\partial \alpha) &=\frac{1}{2\pi i}\int_{\hat{\mathbb{C}}} \gamma_{\zeta}(z)\mu(z) dz \wedge d\bar{z} \\
            & =\mathrm{Res}(\gamma_{\zeta} \cdot \alpha,0)+\mathrm{Res}(\gamma_{\zeta} \cdot \alpha,1) \\
            & \quad+\mathrm{Res}(\gamma_{\zeta} \cdot \alpha,\zeta)+\mathrm{Res}(\gamma_{\zeta} \cdot \alpha,\infty) \\
            & =\alpha(\zeta).
        \end{split}
    \end{equation*}
    Note that $dz \wedge d\bar{z}=-2i dS$. Thus 
    \begin{equation*}
        \alpha(\zeta)=-\frac{1}{\pi} \int_{\mathbb{C}} \mu(z) \gamma_{\zeta}(z)dS.
    \end{equation*}

    For the continuity, first consider $\infty$. By Lemma \ref{lm: estimate L1 norm}, 
    $$|\alpha(\zeta)| \le \frac{1}{\pi} \int_{\mathbb{C}} |\gamma_{\zeta}(z)| dS =\frac{1}{\pi} \|\gamma_{\zeta}\|=O(|\zeta| \log |\zeta|) \quad \text{as} \quad \zeta \to \infty.$$
    Applying the change of variable $w= 1/\zeta$, we have 
    $$|\tilde{\alpha}(w)|=|w^2 \alpha(1/w)|=O(w \log 1/|w|) \to 0 \quad \text{as} \quad w \to 0.$$
    Since $\alpha$ vanishes at $\infty$, this proves the continuity at $\infty$. 

    Note that $\gamma_0=\gamma_1 \equiv 0$. Thus \eqref{eq: explicit form} actually holds for all $\zeta \in \mathbb{C}$. For $\zeta_0, \zeta \in \mathbb{C}$, $|\zeta-\zeta_0|<1/2$, $r>2(|\zeta_0|+1)$ fixed, 
    \begin{equation*}
        \begin{split}
            |\alpha(\zeta)-\alpha(\zeta_0)| & \le \frac{1}{\pi} \int_{\mathbb{C}} |\gamma_{\zeta}(z)-\gamma_{\zeta_0}| dS \\
            & \le \frac{1}{\pi} \int_{D(0,r)} |\gamma_{\zeta}(z)-\gamma_{\zeta_0}(z)|dS + \frac{1}{\pi} \int_{\mathbb{C} \setminus D(0,r)} |\gamma_{\zeta}(z)-\gamma_{\zeta_0}(z)| dS.
        \end{split}
    \end{equation*}
    For the first integral, 
    \begin{equation*}
        \begin{split}
            \int_{D(0,r)} |\gamma_{\zeta}(z)-\gamma_{\zeta_0}(z)| dS & \le |\zeta-\zeta_0|\int_{D(0,r)} \frac{1}{|z|} dS+|\zeta-\zeta_0|\int_{D(0,r)}\frac{1}{|z-1|} dS \\
            & \quad + \int_{D(0,r)} \left| \frac{1}{z-\zeta}-\frac{1}{z-\zeta_0}\right| dS \\
            & \le C_1 |\zeta-\zeta_0|+\int_{D(0,r)} \left| \frac{1}{z-\zeta}-\frac{1}{z-\zeta_0}\right| dS,
        \end{split}
    \end{equation*}
    where $C_1>0$ is a constant depending on $r$. Both $\zeta$ and $\zeta_0$ are contained in $D(0,r)$. So $D(0,r)$ is contained in $D(\zeta, 2r)$ and $D(\zeta_0, 2r)$. By the change of variable via translations $z \mapsto z-\zeta$ and $z \mapsto z-\zeta_0$, 
    \begin{equation*}
        \begin{split}
            \int_{D(0,r)} \left| \frac{1}{z-\zeta}-\frac{1}{z-\zeta_0}\right| \le 2 \int_{D(0,2R)} \frac{1}{|z|} dS  \le 4\pi.
        \end{split}
    \end{equation*}
    Lebesgue's Dominated Convergence Theorem gives
    \begin{equation}\label{eq: converges in disk}
        \int_{D(0,r)} |\gamma_{\zeta}(z)-\gamma_{\zeta_0}(z)| dS \to 0 \quad \text{as} \quad \zeta \to \zeta_0.
    \end{equation}
    For the second one, outside $D(0,r)$, 
    $$|\gamma_{\zeta}(z)|=\frac{|\zeta(\zeta-1)|}{|z(z-1)(z-\zeta)|} \le \frac{C_2}{|z|^3},$$
    where $C_2>0$ is a constant depending on $r$. Since $\gamma_{\zeta}$ converges to $\gamma_{\zeta_0}$ pointwise and $|z|^{-3}$ is integrable on $\mathbb{C} \setminus D(0,r)$, Lebesgue's Dominated Convergence Theorem yields that 
    \begin{equation}\label{eq: converges outside disk}
        \int_{\mathbb{C} \setminus D(0,r)} |\gamma_{\zeta}(z)-\gamma_{\zeta_0}(z)| dS \to 0 \quad \text{as} \quad \zeta \to \zeta_0.
    \end{equation}
    The continuity at $\zeta_0$ follows from \eqref{eq: converges in disk} and \eqref{eq: converges outside disk}.
\end{proof}

Let $\Omega=\hat{\mathbb{C}} \setminus (\sing{f} \cup \{0,1, \infty\})$. Since $\Omega$ contains no singular values of $f$, $f: f^{-1}(\Omega) \to \Omega$ is a covering map. The pull-back 
$$\beta=\frac{\alpha \circ f}{f'}$$
of $\alpha$ is well-defined on $f^{-1}(\Omega)$. 

\begin{lemma}\label{lm: extension of pullback}
    $\beta$ can be extended to a quasiconformal vector on $\hat{\mathbb{C}}$ satisfying
    \begin{enumerate}
        \item $\beta=0$ on $\hat{\mathbb{C}} \setminus f^{-1}(\Omega)$;
        \item $\bar{\partial} \beta=\mu$.
    \end{enumerate}
\end{lemma}
To prove Lemma \ref{lm: extension of pullback}, we use the following characterization by Astorg \cite{Ast17}.
\begin{lemma}\label{lm: extension characterization}[\cite{Ast17}, Theorem A]
    Let $X$ be a hyperbolic open subset of $\hat{\mathbb{C}}$ and $\nu$ be a quasiconformal vector field on $X$. Define the hyperbolic density of $\nu$ with respect to $\rho_{X}$ given by 
    $$\rho_{X}(\nu)(z)=|\nu(z)| \rho_{X}(z), $$
    where $\rho_{X}$ is the density of the hyperbolic metric on $X$. Then the following statements are equivalent.
    \begin{enumerate}
        \item $\rho_X(\nu) \in L^{\infty}(X)$;
        \item the extension $\hat{\nu}$ defined by $\hat{\nu}=\nu$ on $X$ and $\hat{\nu}=0$ on $\hat{\mathbb{C}} \setminus X$ is quasiconformal, and $\bar{\partial} \nu=0$ a.e. on $\hat{\mathbb{C}} \setminus X$.
    \end{enumerate}
\end{lemma}
\begin{proof}[Proof of Lemma \ref{lm: extension of pullback}]
    By \eqref{eq: null for gamma_a} and \eqref{eq: explicit form},the quasiconformal vector field $\alpha$ vanishes on $\hat{\mathbb{C}} \setminus \Omega$. By Lemma \ref{lm: extension characterization}, $\rho_{\Omega}(\alpha) \in L^{\infty}(\Omega)$. Since $f: f^{-1}(\Omega) \to \Omega$ is a covering map, it keeps the hyperbolic metrics. Thus $\rho_{f^{-1}(\Omega)}(\beta) \in L^{\infty}(\hat{\mathbb{C}})$. Again by Lemma \ref{lm: extension characterization}, $\beta$ can be extended to a quasiconformal vector field $\beta$ on $\hat{\mathbb{C}}$, which vanishes on $\hat{\mathbb{C}} \setminus f^{-1}(\Omega)$. 

    In order to show that $\bar{\partial} \beta=\mu$, it will be sufficient to consider $f^{-1}(\Omega)$, since its complement is a countable set hence of measure $0$. For $z \in f^{-1}(\Omega)$, $\beta(z)=\alpha(f(z))/f'(z)$. 

    We have 
    $$\bar{\partial }\beta(z)= \frac{\mu(f(z)) \overline{f'(z)}}{f'(z)}.$$
    If $z \in F(f) \cap f^{-1}(\Omega)$, $f(z) \in F(z)$. Since $\mu$ is supported on $J(f)$, $\bar{\partial }\beta(z)=0=\mu(z)$. If $z \in J(f) \cap f^{-1}(\Omega)$, $\bar{\partial} \beta(z)=B_f\mu(z)=\mu(z)$ by the invariance of $\mu$. 
\end{proof}

Thus $\nu=\beta-\alpha$ is a quasiconformal vector field on $\hat{\mathbb{C}}$ with $\bar{\partial} \nu=0$. By Weyl's lemma (\cite{Wey40}), $\nu$ is holomorphic. So its coefficient takes the form
$$\nu(z)=v_2 z^2+v_1 z+v_0. $$
Since $\alpha$ and $\beta$ both vanish at $0,1$ and $\infty$, $\nu \equiv 0$, i.e. 
\begin{equation}\label{eq: pullback invariant}
    \alpha(f(z))=f'(z) \alpha(z).
\end{equation}
By taking $z=z_0$ a repelling periodic point of period $m$, \eqref{eq: pullback invariant} gives that 
$$\alpha(z_0) \cdot (f^m)'(z_0)=\alpha(z_0).$$
Since $z_0$ is repelling, $\alpha$ must vanish at $z_0$. Since repelling periodic points are dense in $J(f)$ (\cite[Theorem 1]{Bak68}) and $\alpha$ is continuous by Lemma \ref{lm: explicit form of alpha}, we conclude that 
$$\alpha(z)=0, \quad z \in J(f).$$ 
Since $\mu$ supports on $J(f)$, $\bar{\partial} \alpha=\mu=0$ on $F(f)$, i.e. $\alpha$ is holomorphic on $F(f)$. Since $\alpha$ is continuous and $\{z \in \mathbb{C}: \alpha(z) \neq 0\} \subset F(f)$, $\alpha$ is holomorphic on $\mathbb{C}$ by Rad\'o's theorem \cite{Car52}. 

Since $\mu \in L^{\infty}(\mathbb{C}) \subset L^1_{\mathrm{loc}}(\mathbb{C})$, $\mu(z)=0$ for a.e. $z \in \mathbb{C}$, contradicting that $\mu$ does not vanish on a set $U$ of positive measure. 

This completes the proof of Theorem \ref{thm: NILF}.

\subsection*{AI use disclosure}
    This work is part of a project towards non-uniform hyperbolicity in transcendental dynamics, starting from the paper \cite{AC24a,AC24b}. The absence of invariant line fields plays an important role in the study of perturbations of such functions. From August 2025, the authors started to work on NILF for escaping entire functions, following the transfer operator approach as in \cite{UZ07}. 

    Then ChatGPT (6 Astra) suggested to study the action of the transfer operator on the finite-dimensional space spanned by rational kernels with simple poles at singular values (but this is not new). The detailed calculations in the paper were conducted manually. ChatGPT (6.3 Astra) also helped to locate references, such as the generalized Cauchy-Pompeiu formula and Rad\'o's theorem on the holomorphy. 

    The finished article and the exposition have been completely organized and written by the authors, who take full responsibility for the content and correctness of the paper.

\subsection*{Added to the paper}
At the final stage of the preparation of this paper, AI generative proofs of NILF conjecture for the exponential family and rational maps in their full generality was proposed. We then learned from Lasse Rempe that an AI generative proof of NILF conjecture for class $\mathcal{S}$ is also on the way. Though this covers the result in this paper, we still wish to propose our proof for which we have been working for a long time. For another reason, we do not understand the AI generative proof of NILF conjecture yet.

\bibliography{NILF-escaping-Speiser}

\medskip

\noindent
Weiwei Cui and Lingrui Wang\\
Research Center for Mathematics and Interdisciplinary Sciences\\
Shandong University\\
Qingdao, 266237\\
China\\
{\tt Email: weiwei.cui@sdu.edu.cn, lrwang@sdu.edu.cn}

\end{document}